\documentclass[a4paper]{article}%
\usepackage{amsmath}
\usepackage{amsfonts}
\usepackage{amssymb}
\usepackage{amsthm}
\usepackage{graphicx}
\usepackage{enumitem}
\usepackage[hidelinks]{hyperref}
\providecommand{\U}[1]{\protect\rule{.1in}{.1in}}
\newtheorem{theorem}{Theorem}

\newtheorem{lemma}[theorem]{Lemma}

\newcommand{\norm}[1]{\left\|#1\right\|}

\title{Failure of time almost periodicity for KdV and the defocusing
	cubic NLS with smooth limit-periodic initial data}
\author{Shuo Zhang$^{1}$}
\date{}

\begin{document}
	\maketitle
	\begin{abstract}
		We construct global solutions of the Korteweg--de Vries
		equation and the defocusing cubic nonlinear Schr\"odinger equation on the line with smooth limit-periodic initial
		data. In each case, the solution is almost periodic in space at every time and fails
		to be almost periodic in time at every fixed spatial point. This gives a negative
		answer to Deift's question for KdV and to the analogous question for
		the defocusing cubic NLS. The KdV solution also fails to be Stepanov almost periodic on $\mathbb R^2$. For NLS, even the modulus fails to be almost periodic in time at every
		fixed spatial point.
	\end{abstract}
	
	\section{Introduction}
	\footnotetext[1]{School of Math. Nanjing Univ. Nanjing China
		shuozhang@smail.nju.edu.cn.} 
	The study of the Korteweg--de Vries (KdV) and nonlinear Schr\"odinger
	(NLS) equations with almost periodic initial data is an important research topic in integrable systems. On the real line, we write these equations as
	\begin{align}
		\partial_t u
		&= -\partial_x^3 u + 6u\partial_x u,
		& u(0,x) &= u_0(x), \label{4.0}\\
		i\partial_t q
		&= -\tfrac12\partial_x^2 q + |q|^2q,
		& q(0,x) &= q_0(x). \label{0.1}
	\end{align}
	
	For KdV, McKean and Trubowitz \cite{MT} proved that smooth periodic
	initial data give rise to solutions that are almost periodic in time. Deift \cite{Deift08,Deift17} asked whether
	the same conclusion holds for almost periodic initial data on the line.
	Does every such datum give rise to a global solution that is almost
	periodic in time? Egorova \cite{Egorova} proved time almost periodicity for a class
	of limit-periodic data admitting sufficiently rapid periodic approximation.
	For a class of reflectionless initial data, Eichinger, VandenBoom, and
	Yuditskii \cite{EVY} constructed global solutions of the KdV hierarchy
	that are uniformly almost periodic in space and time.
	Binder, Damanik, Goldstein, and Luki\'c \cite{BDGL} proved it for small
	analytic quasiperiodic data with Diophantine frequencies. 
	
	For the defocusing cubic nonlinear Schr\"odinger equation (NLS), Fillman, Li,
	Luki\'c, and Zhou \cite{FLLZ} obtained joint almost periodicity in space
	and time under analogous hypotheses. In joint work with Kotani, Wang, and Xu
	\cite[Theorem~8]{KWXZ}, we proved that for sufficiently regular almost
	periodic initial data, the cubic NLS flow preserves spatial almost
	periodicity and the frequency module. In \cite{Zhang} we proved joint
	almost periodicity in space and time for reflectionless initial data
	with purely absolutely continuous Dirac spectrum $E$, provided that
	$E$ is homogeneous and its gaps satisfy a second-moment condition.
	
	In the KdV example of Chapouto, Killip, and Vi\c{s}an \cite{CKV}, the
	initial datum is continuous and almost periodic. At a later time the
	solution develops spatial discontinuities and hence loses spatial almost
	periodicity. Damanik, Li, and Strungaru \cite[Proposition~2.7 and \S4.3]{DLS}
	showed that the solution remains Stepanov almost periodic in space
	throughout the time interval considered in \cite{CKV}.
	They then asked whether every KdV solution with almost periodic initial
	data is Stepanov almost periodic on $\mathbb R^2$,
	a question that Theorem~\ref{t2} answers in the negative. Damanik, Luki\'c, Volberg, and Yuditskii \cite{DLVY} proposed a
	spectral approach to constructing a KdV solution that fails to be
	almost periodic in time.
	
	Can a solution of \eqref{4.0} or \eqref{0.1} with smooth almost periodic
	initial data remain almost periodic in space at every time and yet fail
	to be almost periodic in time at every fixed spatial point?
	The following theorems give counterexamples to the Deift's conjecture and its NLS analogue. We write $\operatorname{AP}(\mathbb R)$ for the space of Bohr
	almost periodic functions.
	
	\begin{theorem}\label{t2}
		There exists a limit-periodic function
		$u_0\in C_b^\infty(\mathbb R;\mathbb R)$ for which \eqref{4.0} with
		$u(0,\cdot)=u_0$ admits a global classical solution $u$ satisfying
		\begin{align*}
			u(t,\cdot)&\in\operatorname{AP}(\mathbb R)
			&&\text{for every }t\in\mathbb R,\\
			u(\cdot,x)&\notin\operatorname{AP}(\mathbb R)
			&&\text{for every }x\in\mathbb R.
		\end{align*}
		Moreover, $u$ is not Stepanov almost periodic on $\mathbb R^2$.
		The solution is unique in the class of classical
		solutions bounded on every finite time strip.
	\end{theorem}
	
	\begin{theorem}\label{t1}
		There exists a limit-periodic function
		$q_0\in C_b^\infty(\mathbb R;\mathbb C)$ for which
		\eqref{0.1} with $q(0,\cdot)=q_0$ admits a global
		classical solution $q$ satisfying
		\[
		\begin{aligned}
			q(t,\cdot)&\in\operatorname{AP}(\mathbb R)
			&&\text{for every }t\in\mathbb R,\\
			|q(\cdot,x)|&\notin\operatorname{AP}(\mathbb R)
			&&\text{for every }x\in\mathbb R.
		\end{aligned}
		\]
	\end{theorem}
	
	For $\mathbb F=\mathbb R$ or $\mathbb C$, let
	$C_b^\infty(\mathbb R;\mathbb F)$ denote the space of smooth
	$\mathbb F$-valued functions bounded together with all their derivatives.
	We equip this space with the metric
	\[
	d(f,g)=\sum_{k\geq0}2^{-k-1}\min\{1,\norm{f-g}_{C^k}\},
	\qquad
	\norm{f}_{C^k}=\max_{0\leq j\leq k}\norm{f^{(j)}}_\infty .
	\]
	
	In the proof of Theorem~\ref{t2}, Galilean invariance gives periodic
	KdV solutions that are close initially and separate at finitely many
	later times. We approximate these solutions on disjoint spatial
	intervals by a single solution of longer period. Iterating the
	construction gives the required limit-periodic initial datum.
	
	For Theorem~\ref{t1}, we start with periodic solutions that are close
	initially and whose moduli separate at suitable later times.
	For each pair of integers $m\ge2$ and $R\ge1$, Lemma~\ref{l3} gives
	an open dense subset of the neighborhood $\mathcal U$ defined in
	Section~3.2. For each datum in this subset, the modulus of the solution
	has $m$ time translates that are pairwise separated at every
	$x\in[-R,R]$. Baire's theorem then yields a single limit-periodic datum
	for which the modulus fails to be almost periodic in time at every
	spatial point.
	
	\section{A counterexample in the KdV case}
	Write $\norm{u}_{T,k}=\sup_{|t|\le T}\norm{u(t,\cdot)}_{C^k}$.
	Throughout this section,
	\[
	F(x)=\cos(2\pi x), \qquad \varepsilon=1/64.
	\]
	
	\begin{lemma}\label{l4.2}
		Suppose that $U$ is a smooth spatially periodic solution of \eqref{4.0}
		and $\norm{U(0,\cdot)-F}_\infty<1/16$. For every integer $m\ge2$ and
		every $\kappa>0$, there exist $c_1,\ldots,c_m\in(0,\kappa)$ and
		$s_0,\ldots,s_{2m}\in\mathbb R$ such that the spatially periodic solutions
		$U_j(t,x)=c_j+U(t,x+6c_jt)$ satisfy
		\begin{equation}
			\min_{x\in\mathbb R}\min_{1\le i<j\le m}\max_{0\le l\le 2m}
			|U_i(s_l,x)-U_j(s_l,x)|\ge 1-12\varepsilon.
			\label{4.1}
		\end{equation}
	\end{lemma}
	
	\begin{proof}
		By direct substitution, $c+U(t,x+6ct)$ solves \eqref{4.0} for every
		$c\in\mathbb R$. Set $M=2m+1$. By the theorem of McKean and Trubowitz
		\cite{MT}, $t\mapsto U(t,\cdot)$ is almost periodic in the uniform norm.
		Hence there are arbitrarily large $B>0$ such that
		\begin{equation}
			\sup_{t\in\mathbb R}\norm{U(t+B,\cdot)-U(t,\cdot)}_\infty
			<\frac{\varepsilon}{M}.
			\label{4.2}
		\end{equation}
		Choose such a $B$ with $m/(6MB)<\min\{\kappa,\varepsilon\}$ and set
		\[
		c_j=\frac{j}{6MB},\qquad s_l=lB,\qquad
		F_j(l,x)=F(x+jl/M).
		\]
		Then \eqref{4.2} gives
		$\norm{U(s_l,\cdot)-U(0,\cdot)}_\infty\le l\varepsilon/M$.
		Since $6c_js_l=jl/M$, it follows that
		\[
		\norm{U_j(s_l,\cdot)-F_j(l,\cdot)}_\infty
		<1/16+2\varepsilon=6\varepsilon.
		\]
		If $M$ does not divide $j$, then
		\[
		\sum_{l=0}^{M-1} e^{2\pi i jl/M} = 0 \Longrightarrow \sum_{l=0}^{M-1} \cos\left(\theta+\dfrac{2\pi jl}{M}\right)=0 \quad \text{for each } \theta \in \mathbb{R}.
		\]
		Thus, for each $i\neq j$ and $x \in \mathbb{R}$,
		\[
		\sum_{l=0}^{M-1} F_j(l,x)^2=\frac{M}{2},\qquad
		\sum_{l=0}^{M-1}F_i(l,x)F_j(l,x)=0, \qquad \dfrac{1}{M} \sum_{l=0}^{M-1} (F_{i}-F_{j})^{2}=1.
		\]
		Consequently,
		\[
		\max_{0\le l<M}|F_i(l,x)-F_j(l,x)|^2
		\ge \frac1M\sum_{l=0}^{M-1}\bigl(F_i(l,x)-F_j(l,x)\bigr)^2=1,
		\]
		which yields \eqref{4.1}. \bigskip
	\end{proof}
	
	\begin{lemma}\label{l4.3}
		Suppose that $U$ is a smooth spatially $P$-periodic solution of
		\eqref{4.0} with $P\ge1$. Let $m\ge2$ be an integer,
		$U_j(t,x)=c_j+U(t,x+6c_jt)$, and $\rho=\max_{1\le j\le m}|c_j|\le1$.
		Fix a nonnegative integer $k$ and $1\le T_0\le T$.
		For every sufficiently large $D\in P\mathbb N$, there exists a smooth
		spatially $mD$-periodic solution $W$ of \eqref{4.0} such that, with
		$y_j=(j-1)D$,
		\begin{align}
			\max_{1\le j\le m}\,
			\sup_{\substack{|t|\le T\\ |x|\le D/4}}
			|W(t,x+y_j)-U_j(t,x)|&\le C_T D^{-1/2}, \label{4.8}\\
			\norm{W-U}_{T_0,k}&\le C_0\rho+C_T D^{-1/2}. \label{4.9}
		\end{align}
		Here $C_0$ depends only on $U,m,k,T_0$, and $C_T$ only on $U,m,k,T$.
	\end{lemma}
	
	\begin{proof}
		Fix $\chi\in C_c^\infty((-1/2,1/2))$ with $0\le\chi\le1$ and
		$\chi=1$ on $[-1/4,1/4]$. Set
		\[
		H(x)=\sum_{j=1}^m\sum_{p\in\mathbb Z} c_j\chi(x-(j-1)-pm),
		\qquad h(x)=H(x/D).
		\]
		Then $A(t,x)=h(x)+U(t,x+6th(x))$ is smooth and spatially
		$mD$-periodic. Since $h(x+y_j)=c_j$ for $|x|\le D/4$ and
		$y_j\in P\mathbb Z$,
		\begin{equation}
			A(t,x+y_j)=U_j(t,x)\qquad (|x|\le D/4).
			\label{4.6}
		\end{equation}
		The supports of the translates of $\chi$ are disjoint, so
		$\norm{\partial_x^rh}_\infty\le \norm{\chi^{(r)}}_\infty\rho D^{-r}$
		for $r\ge0$. From
		\[
		A(t,x)-U(t,x)
		=h(x)+6th(x)\int_0^1 U_x(t,x+6\theta th(x))\,d\theta
		\]
		and the product and chain rules, we obtain
		\begin{equation}
			\norm{A-U}_{T_0,k}\le C_0\rho .
			\label{4.5}
		\end{equation}
		
		Let $s=\max\{2,k+1\}$ and $\mathcal R=A_t+A_{xxx}-6AA_x$.
		Writing $\xi=x+6th(x)$ and evaluating the derivatives of $U$ at
		$(t,\xi)$, we have
		\begin{align*}
			\mathcal R={}&h'''+(\xi_x^3-1)U_{xxx}
			+3\xi_x\xi_{xx}U_{xx}+\xi_{xxx}U_x\\
			&{}-6A\bigl(h'+(\xi_x-1)U_x\bigr).
		\end{align*}
		Since $\xi_x-1=6th'$ and $\rho\le1$, the derivative bounds on $h$ give
		\[
		\norm{A}_{T,s+1}\le C_T, \qquad \norm{\mathcal R}_{T,s}\le C_T D^{-1}.
		\]
		On the circle of length $L=mD$, use the norm
		\[
		\norm{f}_{H^s}^2=\sum_{r=0}^s\int_0^L |\partial_x^r f|^2\,dx .
		\]
		It follows that
		\begin{equation}
			\sup_{|t|\le T}\norm{\mathcal R(t)}_{H^s}\le C_TD^{-1/2}.
			\label{4.4}
		\end{equation}
		
		Let $W$ be the global smooth $L$-periodic solution of \eqref{4.0}
		with initial value $A(0,\cdot)$.
		Set $w=W-A$ and $Y(t)=\norm{w(t)}_{H^s}$. Then
		\[
		w(0,\cdot)=0,\qquad
		w_t+w_{xxx}=6(Aw)_x+6ww_x-\mathcal R.
		\]
		Write $w_r=\partial_x^rw$ and $A_r=\partial_x^rA$. For $0\le r\le s$,
		integration by parts on the circle gives
		\begin{equation}
			\frac12\frac{d}{dt}\norm{w_r}_2^2
			=6\int_0^L w_r\partial_x^{r+1}(Aw)\,dx
			+6\int_0^L w_r\partial_x^r(ww_x)\,dx-\int_0^L w_r\partial_x^r\mathcal R\,dx . \label{4.3}
		\end{equation}
		For the first term, the Leibniz rule gives
		\[
		\begin{aligned}
			\int_0^L w_r\partial_x^{r+1}(Aw)\,dx
			={}&\left(r+\tfrac12\right)\int_0^L A_xw_r^2\,dx\\
			&{}+\sum_{a=2}^{r+1}\binom{r+1}{a}
			\int_0^L A_a w_{r+1-a}w_r\,dx .
		\end{aligned}
		\]
		By Cauchy--Schwarz,
		\[
		\left| \int_{0}^{L} w_{r}\partial_{x}^{r+1}(Aw) \,dx \right| \leq C_{s}\norm{A}_{C^{s+1}} Y^{2}.
		\]
		For the second term, we have
		\[
		\int_0^L w_r\partial_x^r(ww_x)\,dx
		=-\frac12\int_0^L w_xw_r^2\,dx
		+\sum_{a=1}^r\binom{r}{a}\int_0^L w_rw_aw_{r+1-a}\,dx .
		\]
		For $L\ge1$, the Sobolev inequality on unit intervals and the
		periodicity of $w$ give
		\begin{equation}
			\norm{w_j}_\infty
			\le C\bigl(\norm{w_j}_2+\norm{w_{j+1}}_2\bigr)
			\le C_s Y,\qquad 0\le j\le s-1,
			\label{4.7}
		\end{equation}
		where the constants are independent of $L$. Hence
		\[
		\left| \int_{0}^{L} w_{r}\partial_{x}^{r}(ww_{x}) \,dx \right| \leq C_{s}Y^{3}.
		\]
		For the last term,
		Cauchy--Schwarz yields
		\[
		\left|\sum_{r=0}^s\int_0^L w_r\partial_x^r\mathcal R\,dx\right|
		\le Y\left(\sum_{r=0}^s\norm{\partial_x^r\mathcal R}_2^2
		\right)^{1/2}
		=Y\norm{\mathcal R}_{H^s}.
		\]
		Summing \eqref{4.3} over $r$ and applying the above estimate yields
		\[
		\frac12\left|\frac{d}{dt}Y^2\right|
		\le C_s\bigl(\norm{A}_{C^{s+1}}+Y\bigr)Y^2
		+\norm{\mathcal R}_{H^s}Y.
		\]
		On any interval containing $0$ on which $Y\le1$ and $|t|\le T$,
		apply Gronwall's inequality to $(Y^2+\delta^2)^{1/2}$ in either time
		direction. Using \eqref{4.4} and letting $\delta\downarrow0$, we obtain
		\[
		Y(t)\le C_T\int_0^{|t|}e^{C_T(|t|-\tau)}D^{-1/2}\,d\tau
		\le C_T' D^{-1/2}.
		\]
		Choose $D$ so large that $C_T'D^{-1/2}<1/2$. Since $Y(0)=0$,
		continuity extends the bound to $[-T,T]$.
		By \eqref{4.7} and $k\le s-1$, $\norm{W-A}_{T,k}\le C_TD^{-1/2}$.
		Together with \eqref{4.6} and \eqref{4.5}, this proves
		\eqref{4.8} and \eqref{4.9}. \bigskip
	\end{proof}
	
	\begin{lemma}\label{l4.4}
		Suppose that $U$ is a smooth spatially $P$-periodic solution of
		\eqref{4.0}, where $P\in\mathbb N$, and that
		$\norm{U(0,\cdot)-F}_\infty<1/16$. Given integers $m\ge2$, $k\ge0$,
		numbers $R,T_0\ge1$, and $\eta>0$, there exist a smooth spatially
		$P_V$-periodic solution $V$ of \eqref{4.0} with $P_V\in P\mathbb N$,
		and times $a_1,\ldots,a_m,s_0,\ldots,s_{2m}$ such that
		\begin{align}
			\norm{V-U}_{T_0,k}&<\eta, \label{4.10}\\
			\inf_{|x|\le R}\min_{1\le i<j\le m}\max_{0\le l\le 2m}
			|V(s_l+a_i,x)-V(s_l+a_j,x)|&>1/2. \label{4.11}
		\end{align}
		If $\norm{U}_{1,3}\le K$, the same times also satisfy
		\begin{equation}
			\min_{1\le i<j\le m}\max_{0\le l\le 2m}
			\int_{s_l-1}^{s_l}\int_0^1
			|V(t+a_i,x)-V(t+a_j,x)|\,dx\,dt
			\ge c_K,
			\label{4.15}
		\end{equation}
		where $c_K>0$ depends only on $K$.
	\end{lemma}
	
	\begin{proof}
		Let $C_0$ be as in Lemma~\ref{l4.3} for $U,m,k,T_0$, and set
		$\kappa=\min\{\varepsilon,\eta/(4(1+C_0))\}$.
		Choose $c_j,s_l$ by Lemma~\ref{l4.2}, so that
		$\rho=\max_j|c_j|<\kappa$ and \eqref{4.1} holds.
		Set $T=\max\{T_0,\max_l|s_l|\}$. Choose $D\in P\mathbb N$ sufficiently
		large for Lemma~\ref{l4.3} and such that
		\[
		D/4>R,\qquad C_TD^{-1/2}<\min\{\varepsilon,\eta/4\}.
		\]
		Let $W$ be the corresponding $mD$-periodic solution in Lemma \ref{l4.3}. By its almost
		periodicity in time, there are arbitrarily large $B'>0$ such that
		\[
		\sup_{t\in\mathbb R}\norm{W(t+B',\cdot)-W(t,\cdot)}_\infty
		<\varepsilon/m .
		\]
		Put $d=D/(6B')$, taking $B'$ so large that
		\[
		|d|(1+6T\norm{W}_{T,k+1})<\min\{\varepsilon,\eta/2\}.
		\]
		Set $a_j=(j-1)B'$ and $V(t,x)=d+W(t,x+6td)$. Then $V$ solves
		\eqref{4.0} with spatial period $P_V=mD$. By the mean value theorem,
		$\norm{V-W}_{T_0,k}\le |d|(1+6T_0\norm{W}_{T_0,k+1})<\eta/2$.
		Together with \eqref{4.9}, this gives \eqref{4.10}.
		
		Since $6a_jd=y_j$, we have
		\[
		V(s_l+a_j,x)=d+W(s_l+a_j,x+y_j+6s_ld).
		\]
		Telescoping over the $j-1$ time shifts by $B'$ and then estimating the
		spatial shift at time $s_l$, we obtain
		\[
		\norm{V(s_l+a_j,\cdot)-W(s_l,\cdot+y_j)}_\infty\le |d|+(j-1)\varepsilon/m
		+6|d||s_l|\norm{W_x}_{T,0}<2\varepsilon .
		\]
		By \eqref{4.8}, $|V(s_l+a_j,x)-U_j(s_l,x)|<3\varepsilon$ for
		$|x|\le R$. It follows from \eqref{4.1} that for $1\le i<j\le m$
		and $|x|\le R$,
		\[
		\max_{0\le l\le 2m}|V(s_l+a_i,x)-V(s_l+a_j,x)|
		\ge 1-12\varepsilon-6\varepsilon=1-18\varepsilon>1/2 .
		\]
		This proves \eqref{4.11}.
		
		Suppose now that $\norm{U}_{1,3}\le K$. By \eqref{4.0},
		\[
		\norm{U_t}_{1,0}+2\norm{U_x}_{1,0}\le 3K+6K^2.
		\]
		Choose $0<r\le1$ so that $r(3K+6K^2)<\varepsilon$.
		Let $-r\le h\le0$ and $0\le x\le r$. With $M=2m+1$ and $s_l=lB$
		as in the proof of Lemma~\ref{l4.2}, apply \eqref{4.2} $l$ times
		starting at $h$ and at $0$. Since $|x+6c_jh|\le2r$, the mean value
		theorem gives
		\[
		|U_j(s_l+h,x)-U_j(s_l,0)|
		\le \frac{2l\varepsilon}{M}
		+r\bigl(\norm{U_t}_{1,0}+2\norm{U_x}_{1,0}\bigr)
		<3\varepsilon.
		\]
		Since $a_j=(j-1)B'$, the choice of $B'$ gives
		\[
		\norm{W(t+a_j,\cdot)-W(t,\cdot)}_\infty
		\le (j-1)\varepsilon/m.
		\]
		Using $6a_jd=y_j$ and \eqref{4.8}, we obtain, for $|t|\le T$
		and $|x|\le R$,
		\[
		|V(t+a_j,x)-U_j(t,x)|
		\le |d|+(j-1)\varepsilon/m
		+6|td|\norm{W_x}_{T,0}+C_TD^{-1/2}
		<3\varepsilon.
		\]
		Since $s_l+h,s_l\in[-T,T]$, it follows that
		\[
		|V(s_l+h+a_j,x)-V(s_l+a_j,0)|
		\le 3\varepsilon
		+|U_j(s_l+h,x)-U_j(s_l,0)|+3\varepsilon
		<9\varepsilon.
		\]
		By \eqref{4.11} at $x=0$, for each $i<j$ there is an
		$l\in\{0,\ldots,2m\}$ such that
		\[
		|V(s_l+a_i,0)-V(s_l+a_j,0)|>\frac12.
		\]
		Then
		\[
		|V(s_l+h+a_i,x)-V(s_l+h+a_j,x)|
		>\frac12-18\varepsilon>\frac18
		\qquad (-r\le h\le0,\ 0\le x\le r).
		\]
		With $t=s_l+h$, integration in $(t,x)$ over $[s_l-r,s_l]\times[0,r]$
		gives a lower bound of $r^2/8$. Since $r\le1$, this proves
		\eqref{4.15} with $c_K=r^2/8$. \bigskip
	\end{proof}
	
	\begin{proof}[Proof of Theorem~\ref{t2}]
		Let $U_0$ be the smooth spatially $1$-periodic solution of \eqref{4.0}
		with $U_0(0,\cdot)=F$, and set $T_0=1$. At step $n\ge1$, set
		\[
		m_n=n+1,\qquad R_n=k_n=n,\qquad \eta_n=2^{-n-6}.
		\]
		Apply Lemma~\ref{l4.4} to $U_{n-1}$ on the interval
		$[-T_{n-1},T_{n-1}]$. Denote the resulting solution by $U_n$ and the times by
		$s_{n,l}$ and $a_{n,j}$. Set
		\[
		T_n=\max\left\{T_{n-1}+1,\,
		1+\max_{\substack{0\le l\le2m_n\\1\le j\le m_n}}
		|s_{n,l}+a_{n,j}|\right\}.
		\]
		By \eqref{4.10} and the triangle inequality,
		\begin{equation}
			\norm{U_n-U_{n-1}}_{T_{n-1},n}<\eta_n,\qquad
			\norm{U_n(0,\cdot)-F}_\infty<\sum_{\nu=1}^n\eta_\nu<1/64 .
			\label{4.12}
		\end{equation}
		Thus Lemma~\ref{l4.4} applies at the next step, and the spatial periods
		may be chosen so that each divides the next.
		
		Fix $T>0$ and a nonnegative integer $k$. Since $T_n\to\infty$ and
		$\sum_{n\ge1}\eta_n=1/64$, \eqref{4.12} makes $(U_n)$ a Cauchy
		sequence in $C([-T,T];C_b^k(\mathbb R))$.
		The limits on these strips agree and define a function $u$.
		Passing to the limit in
		\[
		U_n(t,\cdot)=U_n(0,\cdot)+
		\int_0^t (6U_n\partial_xU_n-\partial_x^3U_n)(\tau,\cdot)\,d\tau
		\]
		in each $C_b^k(\mathbb R)$ gives $u_t=6uu_x-u_{xxx}$.
		Repeated time differentiation of this identity gives
		$u\in C^\infty(\mathbb R^2)$. By \cite[Theorem~1.2]{CKV}, $u$ is the
		unique classical solution with these initial data among those bounded on each
		finite time strip. For each fixed $t$, $u(t,\cdot)$ is the uniform
		limit of the periodic functions $U_n(t,\cdot)$, hence is limit-periodic
		and belongs to $\operatorname{AP}(\mathbb R)$. In particular,
		$u_0=u(0,\cdot)$ is limit-periodic and belongs to
		$C_b^\infty(\mathbb R;\mathbb R)$.
		
		Fix $x_0\in\mathbb R$. For every integer $n>\max\{1,|x_0|\}$,
		\eqref{4.11} holds for $U_n$ at $x_0$. All times $s_{n,l}+a_{n,j}$
		belong to $[-T_n,T_n]$, and \eqref{4.12} gives
		$\norm{u-U_n}_{T_n,0}\le\sum_{\nu>n}\eta_\nu$. Therefore
		\begin{equation}
			\min_{1\le i<j\le m_n}\sup_{t\in\mathbb R}
			|u(t+a_{n,i},x_0)-u(t+a_{n,j},x_0)|
			\ge \frac12-2\sum_{\nu>n}\eta_\nu>\frac14 .
			\label{4.14}
		\end{equation}
		If $u(\cdot,x_0)$ were Bohr almost periodic, its translates could be
		covered in the uniform norm by finitely many balls of radius $1/8$.
		By \eqref{4.14}, each ball contains at most one of the $m_n$ indicated
		translates. Since $m_n=n+1\to\infty$, this is impossible. 
		
		Finally, $(U_n)$ is bounded in $C([-1,1];C_b^3(\mathbb R))$.
		Set $K=\sup_{n\ge0}\norm{U_n}_{1,3}$ and write $a_j=a_{n,j}$.
		For each $i<j$, let $I=[s_{n,l}-1,s_{n,l}]$ be the interval
		given by \eqref{4.15} with $U=U_{n-1}$ and $V=U_n$.
		For $t\in I$, both $t+a_i$ and $t+a_j$ lie in $[-T_n,T_n]$. Hence
		\[
		\int_I\int_0^1
		|u(t+a_i,x)-u(t+a_j,x)|\,dx\,dt
		\ge c_K-2\norm{u-U_n}_{T_n,0}.
		\]
		By \eqref{4.12}, the right-hand side is at least $c_K/2$ for all
		sufficiently large $n$. Thus the $m_n$ time translates of $u$ are
		pairwise at distance at least $c_K/2$ in the Stepanov norm.
		Since $m_n\to\infty$ and $c_K$ is independent of $n$, the time
		translates of $u$ are not totally bounded in the Stepanov norm.
		Hence $u$ is not Stepanov almost periodic on $\mathbb R^2$
		by \cite[Remark~B.4]{DLS}. \bigskip
	\end{proof}

	\section{A counterexample in the NLS case}
	\subsection{Birkhoff coordinates}
	Let us first introduce some preliminaries on the Dirac operator with periodic potential.
	On the circle $S^1=\mathbb R/\mathbb Z$, we use the normalization
	\begin{equation}\label{2.1}
		i\partial_t q = -\partial_x^2q + 2|q|^2q .
	\end{equation}
	With the Poisson bracket
	\[
	\{ F,G \} := i \int_{S^{1}} \left( \frac{\delta F}{\delta q} \frac{\delta G}{\delta \overline{q}} -
	\frac{\delta F}{\delta \overline{q}} \frac{\delta G}{\delta q} \right) dx ,
	\]
	equation \eqref{2.1} takes the Hamiltonian form
	\[
	\frac{\partial q}{\partial t} = \{ \mathcal{H},q \} = -i\frac{\delta \mathcal{H}}{\delta \overline{q}},
	\qquad
	\mathcal{H}(q)= \int_{S^{1}} \left( \left|\partial_xq\right|^{2} + |q|^{4} \right) dx ,
	\quad q\in H^1(S^1;\mathbb C).
	\]
	
	For $q\in L^2(S^1;\mathbb C)$, extend $q$ periodically to $\mathbb R$ and set
	\[
	D_q=i\begin{pmatrix}1&0\\0&-1\end{pmatrix}\partial_x
	+\begin{pmatrix}0&q\\\bar q&0\end{pmatrix}.
	\]
	Let $Y(x,\lambda)$ solve
	\[
	D_{q}Y = \lambda Y,\qquad Y(0,\lambda) = I_{2},
	\]
	and define
	\[
	M(\lambda) = Y(1,\lambda), \qquad \Delta(\lambda) = \operatorname{tr} M(\lambda).
	\]
	By Floquet theory, the whole-line periodic operator $D_q$ has purely absolutely continuous spectrum,
	\[
	\sigma(D_{q}) = \sigma_{\mathrm{ac}}(D_{q}) =
	\{ \lambda \in \mathbb{R} : |\Delta(\lambda)| \leq 2 \}.
	\]
	Let $a_j\leq b_j$, $j\in\mathbb Z$, be its ordered gap endpoints, with $a_j=b_j$ for a closed gap.
	
	\begin{lemma}[{\cite[Theorem~1.1 and \S3]{GK}}]\label{l1}
		There exists a canonical diffeomorphism
		\[
		\mathcal{B}:\ell^{2}(\mathbb{Z};\mathbb{C}) \to L^{2}(S^{1};\mathbb{C})
		\]
		with the following properties. We call it the Birkhoff transformation.
		\begin{enumerate}[label=(\alph*),leftmargin=*]
			\item $\mathcal{B}$ is real bianalytic.
			\item For each integer $N\geq 1$, $\mathcal B$ restricts to a diffeomorphism from $\ell_N^2(\mathbb Z;\mathbb C)$ onto the Sobolev space $H^N(S^1;\mathbb C)$, where
			\[
			\ell_{N}^{2}(\mathbb{Z};\mathbb{C}) =
			\left\{ z\in\ell^{2}(\mathbb{Z};\mathbb{C}):
			\sum_{j \in \mathbb{Z}} (1+|j|)^{2N}|z_{j}|^{2}<\infty \right\}.
			\]
			\item $(z_{j}=x_{j}+iy_{j})_{j \in \mathbb{Z}} = \mathcal{B}^{-1}(q)$ are Birkhoff coordinates with the convention $\{x_j,y_k\}=\delta_{jk}$. The Hamiltonian $H(I) = \mathcal{H}(\mathcal{B}(z))$ for NLS is a function of the actions $I_{j}:=|z_{j}|^{2}/2$ only, then
			\[
			I_{j}(t) = I_{j}(0), \qquad \theta_{j}(t) = \theta_{j}(0)+t\omega_{j}(I(0)) \quad (\operatorname{mod} 2\pi),
			\]
			with
			\[
			\omega_{j}(I) = \dfrac{\partial H}{\partial I_{j}};
			\]
			\item The actions are given by
			\[
			I_{j} = \frac{2}{\pi} \int_{a_{j}}^{b_{j}}
			\operatorname{arccosh}\!\left( \frac{|\Delta(\lambda)|}{2} \right) d\lambda,
			\]
			where $\operatorname{arccosh} u=\log(u+\sqrt{u^2-1})$ for $u\geq1$.
		\end{enumerate}
	\end{lemma}
	
	\subsection{Proof of Theorem \ref{t1}}
	For $P>0$, set
	\[
	C_{\mathrm{per}}^{\infty}(P)=\{f\in C^{\infty}(\mathbb R;\mathbb C): f(x+P)=f(x)\text{ for all }x\},
	\]
	and let
	\[
	\mathcal L=\overline{\bigcup_{n\ge1}C_{\mathrm{per}}^\infty(n!)}^{\,d}
	\quad\text{in } C_b^\infty(\mathbb R;\mathbb C).
	\]
	Set
	\[
	F(x)=3+2\cos(2\pi x),\qquad
	\mathcal U=\{f\in\mathcal L:\norm{f-F}_\infty<1/4\}.
	\]
	Denote by $\Phi_t$ the whole-line flow of \eqref{0.1} and put
	$X_5=M_{\infty,1}^{5}(\mathbb R)$. Write $A_t f(x)=|(\Phi_t f)(x)|$. By \cite[Theorem~4 and Lemma~39]{KWXZ}, $\Phi_t$ is continuous on $X_5$, commutes with spatial translations, and
	\begin{equation}
		\norm{f}_\infty\leq C\norm{f}_{X_5}\leq C'\norm{f}_{C^7}. \label{3.0}
	\end{equation}
	For smooth $P$-periodic data, the whole-line and periodic solutions agree by uniqueness in \cite[Theorem~4]{KWXZ}. If $q$ is such a solution of \eqref{0.1}, then $u(s,y)=Pq(2P^2s,Py)$ solves \eqref{2.1} on $S^1$. Thus the angular velocities in the time variable of \eqref{0.1} are
	\[
	\omega_j(I)=\frac{1}{2P^2}\,\partial_{I_j}H(I).
	\]
	For a $P$-periodic potential $f$, its Birkhoff actions and angles
	refer to those of the one-periodic potential $y\mapsto P f(Py)$.
	
	\begin{lemma}\label{l2}
		Let $m\ge2$ and $P\ge1$ be integers, and let $q_*\in\mathcal U$
		be $P$-periodic. For every integer $k\ge0$ and every $\delta>0$,
		there exist $P$-periodic $q_1,\dots,q_m\in\mathcal U$ with
		$\max_j\norm{q_j-q_*}_{C^k}<\delta$ and a nonempty finite set
		$S\subset(0,\infty)$ such that
		\begin{equation}\label{3.1}
			\min_{i\ne j}\inf_{x\in\mathbb R}\max_{s\in S}
			|A_s q_i(x)-A_s q_j(x)|>4/3.
		\end{equation}
	\end{lemma}
	
	\begin{proof}
		Let $u_*(x)=Pq_*(Px)$ and $z^*=\mathcal B^{-1}(u_*)$. Truncate $z^*$ by setting
		\[
		z_{j}^{[L]} = \begin{cases}
			z_{j}^{*}, & |j|\leq L,\\
			0, & |j|>L.
		\end{cases}
		\]
		Since $u_*$ is smooth, $z^*\in\ell_{k+1}^2$ and
		\[
		\norm{z^{[L]}-z^*}_{\ell_{k+1}^2}^2
		=\sum_{|j|>L}(1+|j|)^{2k+2}|z_j^*|^2\longrightarrow 0 .
		\]
		By Lemma~\ref{l1}(b) and the embedding $H^{k+1}(S^1)\hookrightarrow C^k(S^1)$,
		\[
		q^{[L]}(x):=\frac{1}{P}\mathcal B(z^{[L]})(x/P)
		\longrightarrow q_*(x)\quad\text{in }C^k(\mathbb R).
		\]
		Fix $L$ large enough that $\norm{q^{[L]}-q_*}_{C^k}<\delta$ and $\norm{q^{[L]}-F}_\infty<1/4$. Then $J=\{j:z_j^{[L]}\ne0\}$ is finite and nonempty, since $\mathcal B(0)=0$. For $j\in J$, put
		\[
		I_j^*=\tfrac12|z_j^{[L]}|^2,\qquad \theta_j^*=\arg z_j^{[L]}.
		\]
		
		For $I\in(0,\infty)^J$, let $z_j(I,\theta^*)=\sqrt{2I_j}\,e^{i\theta_j^*}$ for $j\in J$ and $z_j(I,\theta^*)=0$ otherwise. Define
		\[
		q(I)(x)=\frac{1}{P}\mathcal B(z(I,\theta^*))(x/P).
		\]
		Then $q(I^*)=q^{[L]}$. By \cite[Proposition~3.3]{BKM}, there are points $I^0$ arbitrarily close to $I^*$ with
		\[
		\det\left(\frac{\partial\omega_j}{\partial I_k}(I^0,0)\right)_{j,k\in J}\ne0 ,
		\]
		where the actions outside $J$ are set to zero. By the inverse function theorem and Lemma~\ref{l1}(b), there is a neighborhood $U$ of such a point on which
		\[
		\Omega_J: I\longmapsto\bigl(\omega_j(I,0)\bigr)_{j\in J}
		\]
		is a diffeomorphism onto its open image and
		\[
		\norm{q(I)-q_*}_{C^k}<\delta,\qquad \norm{q(I)-F}_\infty<1/4
		\quad (I\in U).
		\]
		Choose $\omega^{(1)},\dots,\omega^{(m)}\in\Omega_J(U)$ whose components are jointly rationally independent:
		\[
		\sum_{i=1}^m\sum_{j\in J}h_{ij}\omega_j^{(i)}=0,\quad h_{ij}\in\mathbb Z
		\quad\Longrightarrow\quad h_{ij}=0\text{ for all }i,j.
		\]
		Such choices form the complement of countably many hyperplanes in $\Omega_J(U)^m$. For $1\leq i\leq m$, set
		\[
		I^{(i)}=(\Omega_J|_U)^{-1}(\omega^{(i)}),\qquad
		z_j^{(i)}=
		\begin{cases}
			\sqrt{2I_j^{(i)}}\,e^{i\theta_j^*},& j\in J,\\
			0,&j\notin J,
		\end{cases}
		\]
		and
		\[
		q_i(x)=q(I^{(i)})(x)=\frac{1}{P}\mathcal B(z^{(i)})(x/P).
		\]
		These potentials are smooth and $P$-periodic, hence belong to $\mathcal L$, and the preceding bounds give $q_i\in\mathcal U$.
		
		By Lemma~\ref{l1}(c) and the time scaling above,
		\[
		\theta^{(i)}(t)=\theta^*+t\omega^{(i)}\pmod{2\pi}.
		\]
		Since $F(x)=3+2\cos(2\pi x)$,
		\[
		F(x+\sigma+1/2)-F(x+\sigma)
		=
		\begin{cases}
			-4\cos(2\pi x), & \sigma=0,\\
			\phantom{-}4\sin(2\pi x), & \sigma=1/4.
		\end{cases}
		\]
		Fix $1\le i\le m$ and $\sigma\in\{0,1/4\}$, and set
		\[
		b_{ij}(\sigma)=
		\begin{cases}
			\sigma+1/2, & j=i,\\
			\sigma,     & j\ne i.
		\end{cases}
		\]
		Spatial translations preserve the actions by \cite[Theorem~1.2]{GK}. Let $\vartheta_k^{(j)}$ be the $k$th Birkhoff angle of
		$q_j(\cdot+b_{ij}(\sigma))$.
		Since the frequencies are jointly rationally independent, Kronecker's theorem
		gives, for every $\varepsilon>0$, a time $s_{i,\sigma}>0$ such that
		\[
		\max_{\substack{1\le j\le m\\ k\in J}}
		\operatorname{dist}\bigl(
		\theta_k^*+s_{i,\sigma}\omega_k^{(j)},
		\vartheta_k^{(j)}+2\pi\mathbb Z
		\bigr)<\varepsilon.
		\]
		By continuity of $\mathcal B$, for $\varepsilon$ sufficiently small,
		\[
		\max_{1\le j\le m}
		\norm{\Phi_{s_{i,\sigma}}q_j-q_j(\cdot+b_{ij}(\sigma))}_\infty
		<1/32.
		\]
		Since $F\ge1$ and $\norm{q_j-F}_\infty<1/4$, we obtain
		\[
		\norm{A_{s_{i,\sigma}}q_j-F(\cdot+b_{ij}(\sigma))}_\infty
		<1/32+1/4
		\qquad(1\le j\le m).
		\]
		Set $S=\{s_{i,\sigma}:1\le i\le m,\ \sigma\in\{0,1/4\}\}$.
		Since $\max\{|\cos(2\pi x)|,|\sin(2\pi x)|\}\ge 1/\sqrt{2}$,
		we obtain
		\[
		\min_{i\ne j}\inf_{x\in\mathbb R}\max_{s\in S}
		|A_s q_i(x)-A_s q_j(x)|
		\ge 2\sqrt{2}-2(1/32+1/4)>4/3.
		\]
		This proves \eqref{3.1}. \bigskip
	\end{proof}
	
	\begin{lemma}\label{l3}
		For integers $m\ge2$ and $R\ge1$, let $\mathcal V_{m,R}$ be the set
		of all $f\in\mathcal U$ for which there exist $a_1,\dots,a_m\ge0$
		and a nonempty finite set $S\subset[0,\infty)$ such that
		\[
		\min_{i\ne j}\inf_{|x|\le R}\max_{s\in S}
		|A_{a_i+s}f(x)-A_{a_j+s}f(x)|>1.
		\]
		Then $\mathcal V_{m,R}$ is open and dense in $\mathcal U$.
	\end{lemma}
	
	\begin{proof}
		Fix $f\in\mathcal V_{m,R}$, times $a_j$, and a finite set $S$ as in
		the statement. For $g\in\mathcal U$, put
		\[
		D_g:=\min_{i\ne j}\inf_{|x|\leq R}\max_{s\in S}
		|A_{a_i+s}g(x)-A_{a_j+s}g(x)|.
		\]
		Let $\eta=D_f-1>0$. For fixed $t$ the map $g\mapsto\Phi_tg$ is
		continuous from $\mathcal L$ to $C_b(\mathbb R)$ by the embeddings
		\eqref{3.0} and continuity of the flow on $X_5$. Thus for $g$ in a
		neighborhood of $f$ in $\mathcal U$,
		\[
		\max_{\substack{1\leq j\leq m\\ s\in S}}
		\norm{\Phi_{a_j+s}g-\Phi_{a_j+s}f}_\infty<\frac{\eta}{4}.
		\]
		It follows that $D_g\geq D_f-\eta/2=1+\eta/2>1$.
		Hence $\mathcal V_{m,R}$ is open.
		
		To prove density, let $\mathcal O$ be a nonempty open subset of $\mathcal U$. By the definition of $\mathcal L$, there is a smooth $q_*\in\mathcal O$ with factorial period $P$. Choose $k\geq7$ and $\varepsilon>0$ such that
		\[
		\{g\in\mathcal L:\norm{g-q_*}_{C^k}<\varepsilon\}\subset\mathcal O.
		\]
		Choose $\chi\in C_c^\infty((-1/3,1/3))$ with $0\leq\chi\leq1$ and $\chi=1$ on $[-1/4,1/4]$. Fix $\delta>0$ so that $C_k\delta<\varepsilon$, where $C_k=2^k\norm{\chi}_{C^k}$. Apply Lemma~\ref{l2} to obtain $P$-periodic $q_1,\dots,q_m\in\mathcal U$
		with $\max_j\norm{q_j-q_*}_{C^k}<\delta$ and a finite set $S$
		satisfying \eqref{3.1}.
		
		Set $D_n=n!$ for $n>P$ and $y_j=(j-1)D_n$ for $1\leq j\leq m$. Define the $mD_n$-periodic cutoffs
		\[
		\chi_{j,n}(x)=\sum_{r\in\mathbb Z}\chi\left(\frac{x-y_j-rmD_n}{D_n}\right)
		\quad (1\leq j\leq m).
		\]
		Their supports are pairwise disjoint. By the product rule,
		\[
		w_n=q_*+\sum_{j=1}^m\chi_{j,n}(q_j-q_*),\qquad
		\norm{w_n-q_*}_{C^k}\leq C_k\max_j\norm{q_j-q_*}_{C^k}.
		\]
		Since $mD_n$ divides a factorial, $w_n\in\mathcal L$. Thus $w_n\in\mathcal O$ by $C_k\delta<\varepsilon$ and $\sup_n\norm{w_n}_{C^7}<\infty$. As $P$ divides $D_n$,
		\[
		w_{j,n}(x):=w_n(x+y_j)=q_j(x)\qquad (|x|\leq D_n/4).
		\]
		Consequently $w_{j,n}\to q_j$ in $C^4_{\mathrm{loc}}(\mathbb R)$ and
		\[
		\norm{w_{j,n}}_{X_5}\leq C\norm{w_{j,n}}_{C^7}
		=C\norm{w_n}_{C^7}\leq C\left(\norm{q_*}_{C^7}
		+C_k\max_i\norm{q_i-q_*}_{C^7}\right).
		\]
		By \cite[Proposition~47]{KWXZ}, for each $T>0$,
		\[
		\sup_{|t|\leq T}\norm{\Phi_t w_{j,n}-\Phi_t q_j}_{C^4([-R,R])}\longrightarrow0 .
		\]
		Taking $T=\max S$ and using translation invariance, we get
		\[
		\max_{\substack{1\le j\le m\\s\in S}}
		\norm{(\Phi_s w_n)(\cdot+y_j)-\Phi_s q_j}_{C([-R,R])}
		\longrightarrow0.
		\]
		Fix $n$ so that this maximum is less than $1/32$, and put $w=w_n$.
		By \eqref{3.1},
		\[
		\min_{i\ne j}\inf_{|x|\le R}\max_{s\in S}
		|A_s w(x+y_i)-A_s w(x+y_j)|>5/4.
		\]
		By continuity of the flow there is a neighborhood $U\subset\mathcal O$
		of $w$ in $\mathcal L$ such that
		\[
		\max_{s\in S}\norm{\Phi_s v-\Phi_s w}_\infty<1/16
		\qquad(v\in U).
		\]
		With the period $mD_n$ now fixed, the truncation and perturbation of the actions in the proof of Lemma~\ref{l2} give a smooth $mD_n$-periodic finite-gap potential $w'\in U$ whose active angular velocities are rationally independent. Thus, if $J$ denotes the active set of $w'$ and $\omega_k$, $k\in J$, its angular velocities in the time of \eqref{0.1}, then
		\[
		\sum_{k\in J}n_k\omega_k=0,\quad n_k\in\mathbb Z
		\quad\Longrightarrow\quad n_k=0\quad(k\in J).
		\]
		By the choice of $U$,
		\begin{equation}\label{3.2}
			\min_{i\ne j}\inf_{|x|\leq R}\max_{s\in S}
			|A_s w'(x+y_i)-A_s w'(x+y_j)|>9/8.
		\end{equation}
		Spatial translations preserve all actions by \cite[Theorem~1.2]{GK}.
		Hence $w'$ and $w'(\cdot+y_j)$ lie on the same action torus.
		Write $\theta_k^{(0)}$ and $\theta_k^{(j)}$ for their respective
		angles. Given $\varepsilon>0$, choose $a_j>0$ by Kronecker's theorem
		so that
		\[
		\max_{k\in J}\operatorname{dist}
		\bigl(\theta_k^{(0)}+a_j\omega_k,\theta_k^{(j)}+2\pi\mathbb Z\bigr)
		<\varepsilon.
		\]
		For each $s\in S$ the same bound holds after advancing both points
		by time $s$:
		\[
		\max_{k\in J}\operatorname{dist}
		\bigl(\theta_k^{(0)}+a_j\omega_k+s\omega_k,
		\theta_k^{(j)}+s\omega_k+2\pi\mathbb Z\bigr)<\varepsilon.
		\]
		On this compact torus the potential depends continuously in the
		uniform norm on the angles. Thus, by translation invariance, for
		$\varepsilon$ sufficiently small we have
		\[
		\max_{\substack{1\leq j\leq m\\ s\in S}}
		\norm{\Phi_{s+a_j}w'-(\Phi_s w')(\cdot+y_j)}_\infty
		<\tfrac{1}{32}.
		\]
		Together with \eqref{3.2}, this yields
		\[
		\min_{i\ne j}\inf_{|x|\leq R}\max_{s\in S}
		|A_{a_i+s}w'(x)-A_{a_j+s}w'(x)|>1.
		\]
		Thus $w'\in\mathcal O\cap\mathcal V_{m,R}$. \bigskip
	\end{proof}
	
	\begin{proof}[Proof of Theorem~\ref{t1}]
		The space $\mathcal L$ is a closed subspace of the Fr\'echet space $C_b^\infty(\mathbb R;\mathbb C)$, so its open subset $\mathcal U$ is a Baire space. By Lemma~\ref{l3}, the intersection
		\[
		\bigcap_{m=2}^{\infty}\bigcap_{R=1}^{\infty}\mathcal V_{m,R}
		\]
		is dense in $\mathcal U$. Choose $q_0$ in this intersection. By the definition of $\mathcal L$, $q_0$ is a uniform limit of smooth periodic functions and hence is limit-periodic. By \cite[Theorems~4 and~8]{KWXZ}, the solution $q(t,\cdot)=\Phi_tq_0$ is global and classical, and $q(t,\cdot)\in\operatorname{AP}(\mathbb R)$ for every $t$.
		
		Fix $x_{0}\in\mathbb R$, choose an integer $R>|x_{0}|$, and set
		\[
		B_{x_{0}}(t)=(A_tq_0)(x_{0})=|q(t,x_{0})|.
		\]
		For each $m\geq2$, membership of $q_0$ in $\mathcal V_{m,R}$ gives
		$a_1,\dots,a_m$ and a finite set $S$ such that, for $i\ne j$,
		\[
		\sup_{t\in\mathbb R}|B_{x_{0}}(t+a_i)-B_{x_{0}}(t+a_j)|
		\geq \max_{s\in S}|(A_{a_i+s}q_0)(x_{0})-(A_{a_j+s}q_0)(x_{0})|>1.
		\]
		If $B_{x_{0}}$ were Bohr almost periodic, its translates would form a totally bounded set in the uniform norm. Such a set cannot contain arbitrarily large finite subsets with pairwise distances greater than $1$. Thus $|q(\cdot,x_0)|\notin\operatorname{AP}(\mathbb R)$.
		Since $x_0$ was arbitrary, this proves the theorem.
	\end{proof}

\end{document}